\documentclass[11pt,reqno,a4paper]{amsart}
\usepackage[T1]{fontenc}
\ifdefined\pdfgentounicode
  \IfFileExists{glyphtounicode.tex}{\input{glyphtounicode}\pdfgentounicode=1}{}
  \ifdefined\pdfglyphtounicode
    \pdfglyphtounicode{lessorequalslant}{2A7D}
    \pdfglyphtounicode{greaterorequalslant}{2A7E}
    \pdfglyphtounicode{notbar}{2224}
    \pdfglyphtounicode{square}{25A1}
  \fi
\fi
\usepackage{lmodern,amsmath,mathtools,amssymb,amsthm}
\usepackage[margin=1in]{geometry}
\usepackage{etoolbox}
\usepackage[expansion=false]{microtype}
\usepackage[unicode,hidelinks]{hyperref}
\hypersetup{bookmarksnumbered=true,bookmarksopen=true,bookmarksopenlevel=2,
  bookmarksdepth=2,
  pdftitle={Quantitative bounds for simultaneous popular polynomial differences over prime fields},
  pdfauthor={Aimin Guo and Heng Guo}}

\numberwithin{equation}{section}
\newtheoremstyle{uprightstatement}
  {10pt plus 2pt minus 2pt}{10pt plus 2pt minus 2pt}
  {\normalfont}{}{\bfseries}{.}{.6em}{}
\theoremstyle{uprightstatement}
\newtheorem{theorem}{Theorem}[section]
\newtheorem{lemma}[theorem]{Lemma}
\newtheorem{corollary}[theorem]{Corollary}

\newcommand{\F}{\mathbb F}
\newcommand{\Z}{\mathbb Z}
\newcommand{\Q}{\mathbb Q}
\newcommand{\R}{\mathbb R}
\newcommand{\E}{\mathop{\mathbb{E}}\nolimits}
\newcommand{\ind}{\mathbf{1}}
\newcommand{\eps}{\varepsilon}
\newcommand{\calS}{\mathcal S}
\newcommand{\calB}{\mathcal B}
\newcommand{\calG}{\mathcal G}
\newcommand{\CP}{C_{\mathcal P}}

\newcommand{\manuscriptdisplays}{%
  \setlength{\abovedisplayskip}{12pt plus 2pt minus 3pt}%
  \setlength{\belowdisplayskip}{12pt plus 2pt minus 3pt}%
  \setlength{\abovedisplayshortskip}{7pt plus 2pt minus 2pt}%
  \setlength{\belowdisplayshortskip}{9pt plus 2pt minus 2pt}%
  \setlength{\jot}{5pt}}
\apptocmd{\normalsize}{\manuscriptdisplays}{}{}
\let\le\leqslant
\let\ge\geqslant

\makeatletter
\@ifundefined{subjclassname@2020}{%
  \@namedef{subjclassname@2020}{\textup{2020} Mathematics Subject Classification}%
}{}
\renewcommand{\section}{\@startsection{section}{1}{\z@}%
  {15pt plus 4pt minus 2pt}{6pt}{\normalfont\bfseries\centering}}
\patchcmd{\@setauthors}{\centering\footnotesize}{\centering\small}{}{}
\patchcmd{\@setauthors}{\MakeUppercase{\authors}}{\textsc{\authors}}{}{}
\makeatother

\allowdisplaybreaks[1]

\title[Simultaneous popular polynomial differences]
{Quantitative bounds for simultaneous\\ popular polynomial differences over prime fields}
\author{Aimin Guo}
\address[Aimin Guo]{School of Mathematics and Statistics, Anhui Normal University,\newline
  Wuhu 241002, Anhui, P. R. China}
\email{18339681864@163.com}

\author{Heng Guo}
\address[Heng Guo]{Research Institute of Physical and Chemical Engineering of Nuclear Industry,\newline
  Tianjin 300180, P. R. China}
\email[Heng Guo]{guohengruc@163.com}


\begin{document}

\begin{abstract}
\setlength{\parskip}{3pt}
Conlon, Dong, and Hong asked whether a tower-type bound on $p_0$
is necessary for their theorem on simultaneous popular polynomial
differences to hold for all primes $p\ge p_0$. We answer their question
in the negative by giving a single-exponential bound in $1/\eps$.

Let $k\ge1$ and let $\mathcal P=(P_1,\ldots,P_k)$ be a collection of
polynomials in $\Z[t]$ with zero constant terms, linearly independent
over $\Q$. Put $P_0=0$. We may take
\[
 D_k=3(k+1)\log(8(k+1)).
\]
There is a constant $\CP$, depending only on $\mathcal P$, such that
$\CP\ge D_k+2$.
For $0<\eps\le1/2$ and any prime
$p\ge e^{\CP/\eps}$, every set $A\subseteq\F_p$ of density
$\alpha=|A|/p$ admits at least $\lceil p\,e^{-D_k/\eps}\rceil$
nonzero parameters $d\in\F_p$ for which
\[
 \E_{x\in\F_p}\prod_{i\in S}\ind_A(x+P_i(d))
 \ge\alpha^{|S|}-\eps
\]
holds simultaneously for every nonempty $S\subseteq\{0,\ldots,k\}$,
including those with $0\notin S$. Here $\ind_A$ denotes the indicator
function of $A$ and $\E_{x\in\F_p}$ denotes the uniform average.
\end{abstract}

\maketitle

\section{Introduction}

In the popular difference problem one seeks a nonzero parameter $d$
for which a given configuration occurs in a set $A$ at least as often
as in a random set of the same density, up to a small error.
Bergelson, Host, and Kra~\cite{BHK05} studied this problem in the
setting of multiple recurrence. Frantzikinakis and Kra~\cite{FK}
proved a polynomial multiple recurrence theorem for linearly independent
polynomials, and Lyall and Magyar~\cite{LM} proved a simultaneous
polynomial recurrence theorem. Green~\cite{Green} established the popular
difference theorem for three-term arithmetic progressions in finite
abelian groups of odd order and in integer intervals. Green and
Tao~\cite[Theorem~1.12]{GT10} extended the result to four-term
progressions in integer intervals.

For a prime $p$, write $\F_p$ for the finite field with $p$ elements.
For $A\subseteq\F_p$, let $\ind_A$ denote its indicator function and
$\alpha=|A|/p$ its density. Write $\E_x=\E_{x\in\F_p}$ for the uniform average.

Fix an integer $k\ge1$ and a collection $\mathcal P=(P_1,\ldots,P_k)$
of polynomials in $\Z[t]$ with zero constant terms. For $x,d\in\F_p$,
consider the polynomial configuration
\[
 x,\quad x+P_1(d),\quad \ldots,\quad x+P_k(d),
\]
where we evaluate the polynomials modulo $p$. Put $P_0=0$,
$[k]=\{1,\ldots,k\}$ and $[k]_0=\{0,\ldots,k\}$.
Each nonempty $S\subseteq[k]_0$ indexes a subconfiguration in which
we retain the initial term $x$ precisely when $0\in S$. For fixed $d$, put
\[
 N_S(d)\coloneqq \#\{x\in\F_p:x+P_i(d)\in A\text{ for all }i\in S\}.
\]
Given $\eps>0$, we say that $d$ is \emph{popular} for $S$ if the
density of the corresponding subconfiguration in $A$ satisfies
\[
 \frac{N_S(d)}p=\E_{x\in\F_p}\prod_{i\in S}\ind_A(x+P_i(d))
 \ge\alpha^{|S|}-\eps.
\]

When the polynomial shifts $P_i(d)$, $i\in S$, are distinct,
$\alpha^{|S|}$ is the expected density of this subconfiguration
in a random subset of $\F_p$ obtained by including each element
independently with probability $\alpha$.

We ask how many nonzero parameters $d$ are popular simultaneously for
all nonempty $S$. The case $|S|=1$ is immediate since $N_{\{i\}}(d)=|A|$.
For $k=1$ only the pair $\{0,1\}$ remains. For $k=2$ with $P_1(t)=t$
and $P_2(t)=t^2$, we seek a single nonzero $d$ such that
\[
 \begin{aligned}
 \E_x\ind_A(x)\ind_A(x+d)\ind_A(x+d^2)&\ge\alpha^3-\eps,\\
 \E_x\ind_A(x)\ind_A(x+a)&\ge\alpha^2-\eps
       \qquad(a\in\{d,d^2,d^2-d\}).
 \end{aligned}
\]
The second line gives a Khintchine-type lower bound for each pair.
For $S=\{1,2\}$ the initial term $x$ is omitted and the difference
is $d^2-d$. Indeed, setting $y=x+d$ gives
\[
 \E_x\ind_A(x+d)\ind_A(x+d^2)
 =\E_y\ind_A(y)\ind_A(y+d^2-d).
\]

For linearly dependent polynomials, the simultaneous popular
difference property can fail. For some $\eps>0$ there are sets $A$
such that, for each nonzero $d$, at least one of $d$ and $2d$ fails
to be a popular common difference for three-term arithmetic progressions.
Conlon, Dong, and Hong~\cite[Theorem~1.2]{CDH} proved this over $\F_p^n$
for a fixed sufficiently large prime $p$ as $n$ tends to infinity.
Over $\F_p$ as $p$ tends to infinity, the same conclusion follows from
Shao and Zhang~\cite[Theorem~1.8]{SZ}. The triples $\{0,1,2\}$ and $\{0,2,4\}$
are not congruent under translation or reflection since their
diameters differ.

When $P_1,\ldots,P_k$ are linearly independent over $\Q$,
Conlon, Dong, and Hong~\cite[Theorem~1.1]{CDH} proved that for
$p$ sufficiently large in terms of $\eps$ and $\mathcal P$, every
$A\subseteq\F_p$ admits a nonzero parameter $d$ that is popular
simultaneously for all $S$ containing $0$. In their notation,
$\omega\in\{0,1\}^k$ corresponds to $S=\{0\}\cup\{i\in[k]:\omega_i=1\}$.
Their theorem is stated for subconfigurations containing $x$. In the
proof~\cite[Section~3]{CDH}, however, the same Bohr-good set and
exceptional-set estimates also handle $0\notin S$ by taking the base
function to be the constant function $1$. Thus their proof gives the
same qualitative conclusion for all nonempty $S$ after taking the union
of the finitely many exceptional sets.
Hong~\cite{Hong} considered polynomial shifts along prescribed
directions in higher dimensions.

Conlon, Dong, and Hong~\cite[Section~5]{CDH} asked whether a tower-type
bound in $1/\eps$ is necessary for the least positive integer
$p_0=p_0(\eps,\mathcal P)$ such that their Theorem~1.1 holds for all
primes $p\ge p_0$. For three-term arithmetic progressions, such bounds
are necessary for the length of the interval in the integers~\cite{FPZ}
and for the dimension $n$ of $\F_p^n$ for fixed odd $p$~\cite{FP}.
For polynomials of distinct degrees, Shao and Wang~\cite{SW} obtained
a double-exponential bound $\exp(\exp(\eps^{-O_{\mathcal P}(1)}))$
on the interval length for the full polynomial progression.

For linearly independent polynomials and sufficiently large $p$,
Peluse's finite-field polynomial Szemer\'edi theorem~\cite[Theorem~2.1]{Pel}
gives many popular parameters for each fixed subconfiguration.
The difficulty is to bound from below the number of parameters
that are popular for all subconfigurations simultaneously.

In this setting, Shao and Zhang~\cite[Theorem~1.3]{SZ} proved that
for $\alpha>0$ there is a constant $c=c(\mathcal P,\eps)>0$,
independent of $\alpha$, such that at least $cp$ values of $d$ are
popular simultaneously for all $S$ containing $0$. This count may
include $d=0$. Their theorem also covers certain families of algebraic
complexity one.\footnote{The simultaneous conclusion
of~\cite[Theorem~1.3]{SZ} includes all complexity-zero subfamilies,
which are precisely the linearly independent ones~\cite[Section~1]{SZ}.
In the quadratic example, use $\{t,t^2,t^2-t\}$, which has
complexity one since
$t=u+1/2$ gives $u,u^2+u,u^2$ up to additive constants. The
subfamily $\{t,t^2\}$ gives the triple and the three singleton
subfamilies give the pairs.}
Their proof uses an arithmetic regularity decomposition and a
comparison of mixed moments. It leaves the dependence of $c$ on
$\eps$ unspecified. Our result makes the lower bound
$e^{-D_k/\eps}$ for the proportion explicit and gives a
single-exponential-in-$1/\eps$ threshold for $p$; this is complementary
quantitative information to the positive-proportion conclusion of~\cite{SZ}.

In this paper we build on Shao and Zhang's comparison of mixed
moments~\cite[Proposition~3.5]{SZ}. We use dependent random choice
to construct a common weight for all subconfigurations. For each
subconfiguration we majorize the indicator function of its exceptional
set by a polynomial in the corresponding correlation. The common weight
allows us to bound the sum of the resulting contributions. This gives
a single-exponential bound on $p_0(\eps,\mathcal P)$ and an explicit
lower bound for the proportion of nonzero parameters $d$ that are
popular simultaneously for all nonempty $S$. We thus answer the
question of Conlon, Dong, and Hong in the negative.

\par\pagebreak[3]
\begin{samepage}
\begin{theorem}\label{th:main}
Let $k\ge1$ and let $\mathcal P=(P_1,\ldots,P_k)$ be a collection
of polynomials in $\Z[t]$ with zero constant terms. Suppose that
$P_1,\ldots,P_k$ are linearly independent over $\Q$, and put $P_0=0$.
We may take
\[
 D_k=3(k+1)\log(8(k+1)).
\]
There is a constant $\CP$, depending only on $\mathcal P$, such that
$\CP\ge D_k+2$.
For every $0<\eps\le1/2$, every prime
$p\ge e^{\CP/\eps}$, and every set $A\subseteq\F_p$ of density $\alpha$,
there is a set $\mathcal D\subseteq\F_p\setminus\{0\}$ with
\[
 |\mathcal D|\ge\left\lceil p\,e^{-D_k/\eps}\right\rceil
\]
such that
\begin{equation}\label{eq:popular}
 N_S(d)\ge(\alpha^{|S|}-\eps)p
\end{equation}
holds for every $d\in\mathcal D$ and every nonempty
$S\subseteq[k]_0$.
\end{theorem}
\end{samepage}

The proof gives the same bound for functions $f\colon\F_p\to[0,1]$.
Since the inequalities hold simultaneously, we may fix $d$ and take
a weighted average over the subconfigurations.

\begin{corollary}\label{cor:weighted}
Let $\mathcal P$, $D_k$ and $\CP$ be as in Theorem~\ref{th:main}.
Suppose $0<\eps\le1/2$ and $p\ge e^{\CP/\eps}$ is prime.
Let $f\colon\F_p\to[0,1]$ have mean $\alpha$. Then there are at least
$\lceil p\,e^{-D_k/\eps}\rceil$ nonzero $d\in\F_p$ such that, for every
nonempty $S\subseteq[k]_0$,
\[
 \E_{x\in\F_p}\prod_{i\in S}f(x+P_i(d))
 \ge \alpha^{|S|}-\eps.
\]
Moreover, for every such $d$ and every
$\theta=(\theta_1,\ldots,\theta_k)\in[0,1]^k$,
\[
 \E_{x\in\F_p}\left[f(x)\prod_{i=1}^k
 \bigl(1-\theta_i+\theta_i f(x+P_i(d))\bigr)\right]
 \ge \alpha\prod_{i=1}^k(1-\theta_i+\theta_i\alpha)
 -\eps\left(1-\prod_{i=1}^k(1-\theta_i)\right).
\]
\end{corollary}

In the second inequality we retain the initial term $x$ and select
each index $i\in[k]$ independently with probability $\theta_i$.
The error term is $\eps$ times the probability of selecting at
least one index.

If $P_i(d)=P_j(d)$ for distinct $i,j\in S$, then
$N_S(d)=N_{S\setminus\{j\}}(d)$ and $\alpha^{|S|-1}\ge\alpha^{|S|}$.
For a general $[0,1]$-valued $f$, each index still contributes its
own factor. In the quadratic example, $d=1$ gives
$f(x+1)^2$ for the pair $S=\{1,2\}$.

The condition $\CP\ge D_k+2$ allows us to discard $d=0$ and still
retain at least $\lceil p e^{-D_k/\eps}\rceil$ parameters.
For $\eps>1/2$, the case $\eps=1/2$ gives the required inequalities
for at least $\lceil p e^{-2D_k}\rceil$ nonzero parameters whenever
$p\ge e^{2\CP}$.

\section{Notation and auxiliary lemmas}\label{sec:preliminaries}

Let $\mathcal P$ be as in Theorem~\ref{th:main}. Put $K=k+1$ and
write $u=(u_0,\ldots,u_k)\in\F_p^K$. Averages over finite sets are
uniform unless otherwise specified. Empty products equal $1$ and
all logarithms are natural.

Let $\mu$ denote the uniform probability measure on $\F_p^K$.
For $x,d$ chosen independently and uniformly in $\F_p$, let $\nu$
denote the distribution of the polynomial configuration
\[
 \mathbf u(x,d)\coloneqq (x,x+P_1(d),\ldots,x+P_k(d)).
\]
Write $\E_\mu$ and $\E_\nu$ for the corresponding expectations.
Under $\mu$ the coordinates are independent and uniform. Under $\nu$
each $u_i$ is uniform, but the polynomial shifts $u_i-u_0=P_i(d)$,
$i\in[k]$, are all determined by the same parameter $d$.

Peluse's theorem~\cite[Theorem~2.1]{Pel} gives the following mixing
estimate for polynomial configurations.
\begin{samepage}
\begin{lemma}\label{lem:poly-mix}
There are constants
\[
 C_0\ge1,\qquad \eta>0,\qquad \kappa_{\mathrm{mix}}\ge2,
\]
depending only on $\mathcal P$, such that for every prime
$p\ge\kappa_{\mathrm{mix}}$ and all functions
$g_0,\ldots,g_k\colon\F_p\to[0,1]$,
\begin{equation}\label{eq:mix}
 \left|\E_\nu\prod_{i=0}^k g_i(u_i)
       -\E_\mu\prod_{i=0}^k g_i(u_i)\right|
 \le C_0p^{-\eta}.
\end{equation}
\end{lemma}
\end{samepage}
\begin{proof}
We specialize~\cite[Theorem~2.1]{Pel} to the case without additive
character factors. Write $\Z[t]_0$ for the polynomials in $\Z[t]$ with
zero constant term. For integers $m_1\ge1$ and $m_2\ge0$, Peluse assumes
linear independence over $\Q$ of the polynomials
\[
 P_1,\ldots,P_{m_1},Q_1,\ldots,Q_{m_2}\in\Z[t]_0.
\]
Let $f_i\colon\F_p\to\mathbb C$ for $0\le i\le m_1$, and let
$\chi_j$ be an additive character of $\F_p$ for $1\le j\le m_2$.
Write
\[
 F=(f_0,\ldots,f_{m_1}),\qquad
 \boldsymbol\chi=(\chi_1,\ldots,\chi_{m_2}).
\]
We assume that the $f_i$ are $1$-bounded, meaning that
\[
 |f_i(x)|\le1 \qquad (0\le i\le m_1,\ x\in\F_p).
\]
Let $\boldsymbol\chi_{\mathrm{triv}}$ denote the $m_2$-tuple of trivial
characters. With the additive characters $\chi_j$ in the last $m_2$
positions, the average in~\cite[Section~2.2]{Pel} is
\[
 \Lambda_{P_1,\ldots,P_{m_1}}^{Q_1,\ldots,Q_{m_2}}(F;\boldsymbol\chi)
 \coloneqq \E_{x,d\in\F_p} f_0(x)
   \prod_{i=1}^{m_1}f_i\bigl(x+P_i(d)\bigr)
   \prod_{j=1}^{m_2}\chi_j\bigl(Q_j(d)\bigr).
\]
For some $\gamma>0$ and all sufficiently large primes $p$,
Peluse~\cite[Theorem~2.1]{Pel} proves that
\begin{equation}\label{eq:peluse-original}
 \Lambda_{P_1,\ldots,P_{m_1}}^{Q_1,\ldots,Q_{m_2}}(F;\boldsymbol\chi)
 =\ind_{\{\boldsymbol\chi=\boldsymbol\chi_{\mathrm{triv}}\}}
   \prod_{i=0}^{m_1}\E_{t\in\F_p}f_i(t)+O(p^{-\gamma}).
\end{equation}
The lower bound on $p$, the exponent $\gamma$ and the implied constant
depend only on the polynomials. For $m_1=k$ and $m_2=0$, the empty
product and the indicator function both equal $1$, and we recover
the averaged polynomial counting operator
\[
 \Lambda_{P_1,\ldots,P_k}(F)
 =\E_{x,d\in\F_p} f_0(x)\prod_{i=1}^k
   f_i\bigl(x+P_i(d)\bigr).
\]
The main term is the product of the $k+1$ means.

Let $c_{\mathrm{Pel}}$ be a threshold in~\cite[Theorem~2.1]{Pel}
for $\mathcal P$. For $1\le i\le k$, put $n_i=\deg P_i$.
With $n=\max_{1\le i\le k}n_i$, write
\[
 P_i(t)=\sum_{j=1}^n a_{ij}t^j,\qquad a_{ij}\in\Z,\quad 1\le i\le k.
\]
The matrix $(a_{ij})$ has rank $k$ over $\Q$, so some $k\times k$
minor $\delta_{\mathcal P}$ is nonzero. As in the proof of
\cite[Lemma~3.1]{Pel}, we exclude its prime divisors. We also
exclude the prime divisors of the leading coefficients.
Enlarge $c_{\mathrm{Pel}}$ if necessary so that
\[
 p\ge c_{\mathrm{Pel}}\quad\Longrightarrow\quad
 p\nmid\delta_{\mathcal P}\prod_{i=1}^k a_{i,n_i}.
\]
Writing bars for reduction modulo $p$, we obtain
\[
 \begin{aligned}
 \operatorname{rank}_{\F_p}\bigl((\overline{a_{ij}})_{1\le i\le k,\,1\le j\le n}\bigr)&=k,\\
 \deg\overline P_i&=\deg P_i\quad(1\le i\le k).
 \end{aligned}
\]

Set $\eta=\gamma$ and choose $C_0\ge1$ to dominate the implied
constant in~\eqref{eq:peluse-original}. Taking $f_i=g_i$ for
$0\le i\le k$ gives
\begin{equation}\label{eq:peluse-special}
 \left|
 \E_{x,d\in\F_p}
 g_0(x)\prod_{i=1}^k g_i\bigl(x+P_i(d)\bigr)
 -\prod_{i=0}^k\E_{t\in\F_p}g_i(t)
 \right|
 \le C_0p^{-\eta}.
\end{equation}
This estimate holds uniformly for all $g_i\colon\F_p\to[0,1]$ whenever
\[
 p\ge\kappa_{\mathrm{mix}},\qquad
 \kappa_{\mathrm{mix}}\coloneqq \max\{2,\lceil c_{\mathrm{Pel}}\rceil\}.
\]

For these primes, the two averages in~\eqref{eq:mix} are
\[
 \begin{aligned}
 \E_\nu\prod_{i=0}^k g_i(u_i)
 &=\E_{x,d\in\F_p}g_0(x)\prod_{i=1}^k g_i(x+P_i(d)),\\
 \E_\mu\prod_{i=0}^k g_i(u_i)
 &=\prod_{i=0}^k\E_{t\in\F_p}g_i(t).
 \end{aligned}
\]
Thus~\eqref{eq:mix} follows from~\eqref{eq:peluse-special} by the
definition of $\nu$ and independence under $\mu$.
\end{proof}

For the rest of this section fix $f\colon\F_p\to[0,1]$ with
$\alpha=\E_{t\in\F_p}f(t)$. For each nonempty $S\subseteq[k]_0$,
write $u_S=(u_i)_{i\in S}$ and $S^c=[k]_0\setminus S$. Define the
correlation $C_S$ and the quantity $a_S$ by
\[
 C_S(u)\coloneqq \E_{y\in\F_p}\prod_{i\in S}f(y+u_i),\qquad
 a_S\coloneqq \alpha^{|S|}.
\]
Since $C_{\{i\}}(u)=\alpha$ for every $i$, we put
\[
 \calS\coloneqq \{S\subseteq[k]_0:|S|\ge2\}.
\]

Since $C_S(u)$ depends only on $u_S$, we also write $C_S(u_S)$.
For a weight $W\colon\F_p^K\to[0,\infty)$, define its marginal on
$S$ by
\[
 W_S(u_S)\coloneqq \E_{u_{S^c}}W(u).
\]
Thus we average over the coordinates in $S^c$ with $u_S$ fixed.
In particular, $W_{[k]_0}=W$. We seek a common weight whose marginal
$W_S$ is small whenever the correlation $C_S(u_S)$ is small compared
with $a_S$.
\par\pagebreak[3]
\begin{samepage}
\begin{lemma}\label{lem:common-weight}
Suppose $\alpha>0$ and let $r\ge1$ be an integer. Put
\[
 M\coloneqq \left(\frac{2}{\alpha^r}\right)^K.
\]
Let $z=(z_1,\ldots,z_r)$ be uniform on $\F_p^r$, so its coordinates
are independent and uniform. Write $\E_z$ and $\Pr_z$ for expectation
and probability with respect to this sample. For $t\in\F_p$, define
\[
 h_z(t)\coloneqq\prod_{\ell=1}^r f(z_\ell+t),\qquad
 \tau_z\coloneqq\E_{t\in\F_p}h_z(t).
\]
There exist nonnegative coefficients $\rho_z$ with $\E_z\rho_z\le M$
for which the weight
\begin{equation}\label{eq:weight-form}
 W(u)=\E_z\left[\rho_z\prod_{i=0}^k h_z(u_i)\right]
\end{equation}
satisfies the pointwise and mean bounds
\begin{equation}\label{eq:weight-bounds}
 0\le W(u)\le M,\qquad \tfrac12\le\E_\mu W\le1.
\end{equation}
For every $S\in\calS$ and every $u_S$, this same weight satisfies
\begin{equation}\label{eq:marginal-bound}
 W_S(u_S)\le 2^{|S|-1}\left(\frac{C_S(u_S)}{a_S}\right)^r.
\end{equation}
\end{lemma}
\end{samepage}
\begin{proof}
Because we need to control the union of the exceptional sets over all
$S$, we need one weight whose marginals are controlled for every $S$;
separate weights would not bound their total contribution in a single
weighted average. We use dependent random choice~\cite{FS} with the same sample $z$
in all $K$ coordinates. The independence of $z_1,\ldots,z_r$ gives
the factor $C_S(u_S)^r$ in~\eqref{eq:marginal-bound} for every $S$.
We choose the coefficients $\rho_z$ before fixing $S$.

The density $\tau_z/\alpha^r$ has mean $1$ with respect to the
uniform measure on $\F_p^r$. Under this density the samples with
$\tau_z<\alpha^r/2$ have total mass at most $1/2$.
We discard these samples and multiply the density on the remaining
samples by $\tau_z^{-K}\le M$ to obtain $\rho_z$ as
in~\eqref{eq:rho-definition}. Thus $\E_z\rho_z\le M$, and
$0\le h_z\le1$ gives $W(u)\le\E_z\rho_z$.

For $f=\ind_A$, consider the bipartite graph on two copies of $\F_p$
in which $y$ and $t$ are adjacent if $y+t\in A$. Let $T_z$ be the
common neighborhood of $z_1,\ldots,z_r$ in the second vertex class.
For fixed $u$ and nonempty
$S\subseteq[k]_0$, the probability that a given $z_\ell$ is adjacent
to all $u_i$ with $i\in S$ equals $C_S(u)$.
Independence gives
\[
 \Pr_z(u_i\in T_z\text{ for all }i\in S)
 =\left(\E_{y\in\F_p}\prod_{i\in S}\ind_A(y+u_i)\right)^r
 =C_S(u)^r.
\]
For $f=\ind_A$ the definitions give
\[
 T_z=\bigcap_{\ell=1}^r(A-z_\ell),\qquad
 h_z=\ind_{T_z},\qquad \tau_z=\frac{|T_z|}{p}.
\]

For general $f$, the product $h_z$ of translates of $f$ plays the
role of $\ind_{T_z}$. Since $0\le f\le1$, we have $0\le h_z,\tau_z\le1$.
Fix $u$ and a nonempty $S\subseteq[k]_0$. Grouping the factors
according to $z_\ell$ and using independence, we obtain
\begin{equation}\label{eq:survive}
 \begin{aligned}
 \E_z\prod_{i\in S}h_z(u_i)
 &=\E_{z_1,\ldots,z_r}\prod_{\ell=1}^r\prod_{i\in S}f(z_\ell+u_i)\\
 &=\prod_{\ell=1}^r\left(\E_{z_\ell\in\F_p}
                          \prod_{i\in S}f(z_\ell+u_i)\right)
 =C_S(u)^r.
 \end{aligned}
\end{equation}
Each translate of $f$ has mean $\alpha$. Averaging first over $z$ gives
\[
 \begin{aligned}
 \E_z\tau_z
 &=\E_{t\in\F_p}\E_z\prod_{\ell=1}^r f(z_\ell+t)\\
 &=\E_{t\in\F_p}\prod_{\ell=1}^r\E_{z_\ell\in\F_p}f(z_\ell+t)
 =\E_{t\in\F_p}\alpha^r=\alpha^r.
 \end{aligned}
\]

We now construct a common weight for all $S$. For fixed $z$, the
independence of the coordinates under $\mu$ gives
\[
 \E_\mu\prod_{i=0}^k h_z(u_i)
 =\prod_{i=0}^k\E_{u_i\in\F_p}h_z(u_i)=\tau_z^K.
\]
For $\tau_z>0$, dividing by $\tau_z^K$ normalizes the product to have
mean $1$. To bound the normalizing factor, we restrict $z$ to the set
\[
 \calB\coloneqq \{z\in\F_p^r:\tau_z\ge\alpha^r/2\}.
\]
For these samples,
\[
 \tau_z^{-K}\le \left(\frac{2}{\alpha^r}\right)^K=M.
\]
Averaging these normalized products uniformly over $\F_p^r$,
with the product set equal to zero off $\calB$, gives total mass
\[
 \frac{1}{p^r}\sum_{z\in\calB}
 \frac{1}{\tau_z^K}\E_\mu\prod_{i=0}^k h_z(u_i)
 =\frac{|\calB|}{p^r}=\Pr_z(z\in\calB).
\]
This probability can decay exponentially in $r$.
For example, take $f=\ind_{\{0\}}$, so $\alpha=1/p$.
The sets $\{-z_\ell\}$ have a common point precisely when all
sampled points coincide. Hence
\[
 \tau_z=
 \begin{cases}
  \alpha,& z_1=\cdots=z_r,\\
  0,& \text{otherwise}.
 \end{cases}
\]
Since $\alpha\ge\alpha^r/2$, exactly the samples in the first
case belong to $\calB$. Given $z_1$, each of the other $r-1$
points equals $z_1$ independently with probability $\alpha$. Thus
\[
 \Pr_z(z\in\calB)=\alpha^{r-1}.
\]

To retain at least half the mass, we weight the samples in proportion
to $\tau_z$, keeping $\E_z$ as the uniform average. The factor
$\lambda_z\coloneqq\tau_z/\alpha^r$ satisfies
\[
 \lambda_z\ge0,\qquad
 \E_z\lambda_z=\frac{\E_z\tau_z}{\alpha^r}=1.
\]
Thus $\lambda_z$ is a probability density relative to the uniform
measure on $\F_p^r$. For $z\in\calB^c=\F_p^r\setminus\calB$ we have
$\lambda_z<1/2$, so
\begin{equation}\label{eq:retained}
 \begin{aligned}
 \E_z[\ind_{\calB}(z)\lambda_z]
 &=\E_z\lambda_z-\E_z[\ind_{\calB^c}(z)\lambda_z]\\
 &\ge1-\frac12\,\frac{|\F_p^r\setminus\calB|}{p^r}\ge\frac12.
 \end{aligned}
\end{equation}
Thus $\calB$ has measure at least $1/2$ under the distribution with
density $\lambda_z$. We restrict this measure to $\calB$ without
renormalizing. Since $\tau_z>0$ on $\calB$, we may define
\begin{equation}\label{eq:rho-definition}
 \rho_z\coloneqq
 \begin{cases}
   \lambda_z\tau_z^{-K}, & z\in\calB,\\
   0, & z\notin\calB.
 \end{cases}
\end{equation}
The corresponding weight is
\begin{equation}\label{eq:Wfull}
 W(u)\coloneqq \E_z\left[\rho_z\prod_{i=0}^k h_z(u_i)\right].
\end{equation}
To compute its mean, normalize the individual factors by setting
\[
 \widetilde h_z(t)\coloneqq
 \begin{cases}
  h_z(t)/\tau_z,& z\in\calB,\\
  0,& z\notin\calB.
 \end{cases}
\]
Substitution into~\eqref{eq:Wfull} gives
\[
 W(u)=\E_z\left[\ind_{\calB}(z)\lambda_z
             \prod_{i=0}^k\widetilde h_z(u_i)\right].
\]
For $z\in\calB$, each factor has mean $1$, since
\[
 \E_{t\in\F_p}\widetilde h_z(t)=\frac{\E_{t\in\F_p}h_z(t)}{\tau_z}=1.
\]
By independence under $\mu$ and~\eqref{eq:retained},
\begin{equation}\label{eq:mass}
 \E_\mu W=\E_z[\rho_z\tau_z^K]
         =\E_z[\ind_{\calB}(z)\lambda_z]\in[1/2,1].
\end{equation}

On $\calB$, the bound $\tau_z\ge\alpha^r/2$ gives
$\tau_z^{-K}\le M$. As $\rho_z=0$ off $\calB$, we have
\[
 0\le\rho_z\le\left(\frac{2}{\alpha^r}\right)^K
                  \ind_{\calB}(z)\lambda_z
                  \qquad(z\in\F_p^r).
\]
Averaging over $z$, we obtain
\begin{equation}\label{eq:rho}
 \E_z\rho_z
 \le \left(\frac{2}{\alpha^r}\right)^K
      \E_z[\ind_{\calB}(z)\lambda_z]
 \le \left(\frac{2}{\alpha^r}\right)^K=M.
\end{equation}
Since $0\le h_z\le1$, equations~\eqref{eq:Wfull} and~\eqref{eq:rho}
give
\[
 0\le W(u)\le\E_z\rho_z\le M\qquad(u\in\F_p^K).
\]
It remains to prove~\eqref{eq:marginal-bound}. Fix $S\in\calS$
and write $s=|S|$. Recall that
\[
 W_S(u_S)=\E_{u_{S^c}}W(u).
\]
For fixed $z$, averaging over each of the $K-s$ coordinates in
$S^c$ contributes a factor $\tau_z$. Thus
\[
 \E_{u_{S^c}}\prod_{i=0}^k h_z(u_i)
 =\left(\prod_{i\in S^c}\E_{u_i}h_z(u_i)\right)
    \prod_{i\in S}h_z(u_i)
 =\tau_z^{K-s}\prod_{i\in S}h_z(u_i).
\]
When $S=[k]_0$, the empty product gives $\tau_z^0=1$ even if
$\tau_z=0$. Averaging~\eqref{eq:Wfull} over $u_{S^c}$ now gives
\begin{equation}\label{eq:outside}
 W_S(u_S)=\E_z\left[\rho_z\tau_z^{K-s}\prod_{i\in S}h_z(u_i)\right].
\end{equation}
On $\calB$ we have $\tau_z\ge\alpha^r/2$. Since $s\ge2$, the
exponent $1-s$ is negative, so
\[
 \tau_z^{1-s}\le(\alpha^r/2)^{1-s}.
\]
Using~\eqref{eq:rho-definition} and $\lambda_z=\tau_z/\alpha^r$ gives
\[
 \begin{aligned}
 \rho_z\tau_z^{K-s}
 &=\lambda_z\tau_z^{-s}=\alpha^{-r}\tau_z^{1-s}\\
 &\le\alpha^{-r}(\alpha^r/2)^{1-s}
 =2^{s-1}\alpha^{-rs}.
 \end{aligned}
\]
Since $\rho_z$ vanishes off $\calB$, this estimate holds uniformly
in $z$. Substituting it into~\eqref{eq:outside} and
applying~\eqref{eq:survive}, we obtain
\begin{equation}\label{eq:marginal}
 \begin{aligned}
 W_S(u_S)&\le 2^{s-1}\alpha^{-rs}\E_z\prod_{i\in S}h_z(u_i)\\
 &=2^{s-1}\alpha^{-rs}C_S(u_S)^r
 =2^{s-1}\left(\frac{C_S(u_S)}{\alpha^s}\right)^r.
 \end{aligned}
\end{equation}
We use the same sample $z$ and the same coefficients $\rho_z$ for all
$S$. The choice of $S$ enters only when we form the marginal $W_S$.
\end{proof}

Shao and Zhang~\cite[Proposition~3.5]{SZ} compare mixed moments
by grouping factors with the same shift. For $S\in\calS$ and an
integer $j\ge0$, we apply this argument to the weighted moments
$\E_\nu[W C_S^j]$ and $\E_\mu[W C_S^j]$. Grouping the factors by
coordinate gives $k+1$ functions taking values in $[0,1]$, regardless
of $j$. Thus Lemma~\ref{lem:poly-mix} gives an error term uniform in $j$.
\begin{lemma}\label{lem:mixed-moments}
Let $\mathcal P$ and $\kappa_{\mathrm{mix}}$ be as in
Lemma~\ref{lem:poly-mix}, and let $p\ge\kappa_{\mathrm{mix}}$ be prime.
Take $W$ and $M$ as in Lemma~\ref{lem:common-weight}.
For every $S\in\calS$ and every integer $j\ge0$,
\begin{equation}\label{eq:mixed}
 \left|\E_\nu[W C_S^j]-\E_\mu[W C_S^j]\right|\le MC_0p^{-\eta},
\end{equation}
where $C_S^0$ denotes the constant function $1$.
\end{lemma}
\begin{proof}
Fix $S\in\calS$. We first illustrate the argument for $j=2$.
Expanding the square and averaging over independent uniform
$y_1,y_2\in\F_p$, we obtain
\[
 C_S(u)^2
 =\E_{y_1,y_2\in\F_p}\prod_{i\in S}
     \bigl[f(y_1+u_i)f(y_2+u_i)\bigr].
\]
For fixed $z$, we multiply by the product in~\eqref{eq:weight-form}
and group together all the factors that depend on the same
coordinate $u_i$. Thus
\[
 \begin{aligned}
 &C_S(u)^2\prod_{i=0}^k h_z(u_i)\\
 &\quad=\E_{y_1,y_2\in\F_p}\left[
 \prod_{i\in S}\bigl[h_z(u_i)f(y_1+u_i)f(y_2+u_i)\bigr]
 \prod_{i\in S^c}h_z(u_i)\right].
 \end{aligned}
\]

For general $j\ge1$, we expand the $j$th power using independent
averaging variables $y_1,\ldots,y_j$. With $\mathbf y=(y_1,\ldots,y_j)$
uniform on $\F_p^j$ and independent of $z$, we obtain
\begin{equation}\label{eq:moment}
 \begin{aligned}
 C_S(u)^j
 &=\prod_{\ell=1}^j\left(\E_{y_\ell\in\F_p}
       \prod_{i\in S}f(y_\ell+u_i)\right)\\
 &=\E_{\mathbf y\in\F_p^j}\prod_{i\in S}\prod_{\ell=1}^j
       f(y_\ell+u_i).
 \end{aligned}
\end{equation}
For fixed $(z,\mathbf y)$ and $i\in[k]_0$, define
\[
 g_i(t)\coloneqq
 \begin{cases}
   \displaystyle h_z(t)\prod_{\ell=1}^j f(y_\ell+t),& i\in S,\\[5pt]
   h_z(t),& i\notin S.
 \end{cases}
\]
Each $g_i$ is nonnegative and $1$-bounded. The number of factors in
$g_i$ for $i\in S$ depends on $j$, but the number of functions $g_i$
is always $k+1$. For fixed $z$ and $u$, equation~\eqref{eq:moment} gives
\[
 \begin{aligned}
 \E_{\mathbf y}\prod_{i=0}^k g_i(u_i)
 &=\left(\prod_{i=0}^k h_z(u_i)\right)
   \E_{\mathbf y}\prod_{i\in S}\prod_{\ell=1}^j f(y_\ell+u_i)\\
 &=\left(\prod_{i=0}^k h_z(u_i)\right)C_S(u)^j.
 \end{aligned}
\]
Let $\sigma\in\{\mu,\nu\}$. Averaging first over $z$ with weights
$\rho_z$ as in~\eqref{eq:weight-form} and then over $u$ with respect
to $\sigma$, we obtain
\[
 \begin{aligned}
 W(u)C_S(u)^j
 &=\E_z\E_{\mathbf y}\left[\rho_z\prod_{i=0}^k g_i(u_i)\right],\\
 \E_\sigma[W C_S^j]
 &=\E_z\E_{\mathbf y}\left[\rho_z\,
     \E_\sigma\prod_{i=0}^k g_i(u_i)\right].
 \end{aligned}
\]
For fixed $(z,\mathbf y)$, the coefficient $\rho_z$ is constant in $u$.
Applying the triangle inequality and the mixing estimate~\eqref{eq:mix}
to $g_0,\ldots,g_k$, we obtain
\begin{equation}\label{eq:mixed-proof}
 \begin{aligned}
 &\left|\E_\nu[W C_S^j]-\E_\mu[W C_S^j]\right|\\
 &\quad\le \E_z\E_{\mathbf y}
     \left[\rho_z
       \left|\E_\nu\prod_{i=0}^k g_i(u_i)
             -\E_\mu\prod_{i=0}^k g_i(u_i)\right|\right]\\
 &\quad\le C_0p^{-\eta}\,\E_z\rho_z\le MC_0p^{-\eta}.
 \end{aligned}
\end{equation}

For $j=0$, the products over $\ell$ in the definition of $g_i$
are empty, so $g_i=h_z$ for every $i$. Applying~\eqref{eq:mix} to the product of the
$h_z(u_i)$ for each $z$ and averaging with weight $\rho_z$ gives
\begin{equation}\label{eq:mixed0-proof}
 \begin{aligned}
 \left|\E_\nu W-\E_\mu W\right|
  &\le \E_z\left[\rho_z
       \left|\E_\nu\prod_{i=0}^k h_z(u_i)
             -\E_\mu\prod_{i=0}^k h_z(u_i)\right|\right]\\
  &\le C_0p^{-\eta}\,\E_z\rho_z\le MC_0p^{-\eta}.
 \end{aligned}
\end{equation}
In both cases $\E_z\rho_z\le M$ by~\eqref{eq:rho}, proving~\eqref{eq:mixed}.
\end{proof}
\section{Proofs of Theorem~\ref{th:main} and Corollary~\ref{cor:weighted}}\label{sec:transfer}

\begin{proof}[\normalfont\bfseries Proof of Theorem~\ref{th:main}]
Fix a prime $p$ and $0<\eps\le1/2$. We first prove the bound for a
function $f\colon\F_p\to[0,1]$ of mean $\alpha$ and then take $f=\ind_A$.
For this $f$ we use the notation $C_S$, $a_S$ and $\calS$ from
Section~\ref{sec:preliminaries}.

We express the proportion of parameters $d$ satisfying all the
inequalities as the $\nu$-measure of a set. We then minorize the
indicator function of this set by a polynomial in the correlations
$C_S$. Using the common weight from Lemma~\ref{lem:common-weight},
we estimate the weighted average of this polynomial under $\mu$.
Lemma~\ref{lem:mixed-moments} gives the corresponding estimate
under $\nu$.

For each nonempty $S\subseteq[k]_0$, the change of variables $w=y+x$ gives
\begin{equation}\label{eq:translate}
 \begin{aligned}
 C_S(\mathbf u(x,d))
 &=\E_{y\in\F_p}\prod_{i\in S}f(y+x+P_i(d))\\
 &=\E_{w\in\F_p}\prod_{i\in S}f(w+P_i(d)).
 \end{aligned}
\end{equation}
Thus the correlation depends only on $d$. For $f=\ind_A$, it is the
density of the corresponding subconfiguration in $A$, since
\[
 C_S(\mathbf u(x,d))
 =\frac1p\left|\bigcap_{i\in S}(A-P_i(d))\right|
 =\frac{N_S(d)}p.
\]

Let $\mathcal D_0$ be the set of all $d\in\F_p$ for which
\[
 \E_{w\in\F_p}\prod_{i\in S}f(w+P_i(d))
 \ge\alpha^{|S|}-\eps
\]
holds simultaneously for every nonempty $S\subseteq[k]_0$.
Recall that $a_S=\alpha^{|S|}$ and put
\[
 \calG\coloneqq \bigcap_{\varnothing\ne S\subseteq[k]_0}
  \{u\in\F_p^K:C_S(u)\ge a_S-\eps\}.
\]
By~\eqref{eq:translate}, $\mathbf u(x,d)\in\calG$ if and only if
$d\in\mathcal D_0$. Averaging over $x$ and $d$, we obtain
\begin{equation}\label{eq:counting}
 \frac{|\mathcal D_0|}{p}
 =\E_{d\in\F_p}\ind_{\mathcal D_0}(d)
 =\E_{x,d\in\F_p}\ind_{\calG}(\mathbf u(x,d))
 =\nu(\calG).
\end{equation}
Our goal is to prove $\nu(\calG)\ge2e^{-D_k/\eps}$ for
$p\ge e^{\CP/\eps}$. We choose $D_k$ and $\CP$
in~\eqref{eq:Dk} and~\eqref{eq:CP-choice}, respectively. The factor
$2$ allows us to discard $d=0$ at the end.

Assume for now that $p\ge\kappa_{\mathrm{mix}}$ and write
the mixing error $C_0p^{-\eta}$ as in Lemma~\ref{lem:poly-mix}.
Fix a nonempty $S\subseteq[k]_0$. Under $\mu$ the coordinates
$u_i$ are independent and uniform. For each $y$ we have
$\E_{u_i}f(y+u_i)=\alpha$, so
\begin{equation}\label{eq:mean}
 \begin{aligned}
 \E_\mu C_S
 &=\E_{u_0,\ldots,u_k}\E_{y\in\F_p}
       \prod_{i\in S}f(y+u_i)\\
 &=\E_{y\in\F_p}\prod_{i\in S}\E_{u_i\in\F_p}f(y+u_i)\\
 &=\E_{y\in\F_p}\prod_{i\in S}\alpha
 =\alpha^{|S|}=a_S.
 \end{aligned}
\end{equation}
For each fixed $y$, take $g_i(t)=f(y+t)$ for $i\in S$ and $g_i=1$
otherwise. Applying~\eqref{eq:mix} and averaging over $y$ gives
\[
 \begin{aligned}
 \left|\E_\nu C_S-\E_\mu C_S\right|
 &=\left|\E_{y\in\F_p}\left(
      \E_\nu\prod_{i\in S}f(y+u_i)
      -\E_\mu\prod_{i\in S}f(y+u_i)\right)\right|\\
 &\le \E_{y\in\F_p}\left|
      \E_\nu\prod_{i\in S}f(y+u_i)
      -\E_\mu\prod_{i\in S}f(y+u_i)\right|\\
 &\le C_0p^{-\eta}.
 \end{aligned}
\]
Since~\eqref{eq:mean} gives $\E_\mu C_S=a_S$, we conclude that
\[
 \big|\E_\nu C_S-a_S\big|\le C_0p^{-\eta}.
\]
Moreover, since $C_S(\mathbf u(x,d))$ is independent of $x$,
\[
 \E_\nu C_S=\E_{x,d}C_S(\mathbf u(x,d))
 =\E_d C_S(\mathbf u(0,d)).
\]
For this fixed $S$, let $q_S$ be the proportion of $d\in\F_p$
with $C_S(\mathbf u(0,d))\ge a_S-\eps$.
 \par\medskip
\noindent\textbf{Case 1 ($a_S\le\eps$).} Then $q_S=1$.
 \par\medskip
\noindent\textbf{Case 2 ($a_S>\eps$).} The bound $C_S\le1$ gives
\[
 a_S-C_0p^{-\eta}\le\E_\nu C_S\le q_S+(1-q_S)(a_S-\eps).
\]
In Case 2, $1-a_S+\eps<1$, so under $C_0p^{-\eta}\le\eps/2$ we have
\[
 q_S\ge\frac{\eps-C_0p^{-\eta}}{1-a_S+\eps}\ge\frac{\eps}{2}.
\]
Thus in both cases, if $C_0p^{-\eta}\le\eps/2$ and $p\ge4/\eps$, at least
$\eps p/2-1\ge\eps p/4$ nonzero parameters satisfy the required
inequality for this $S$. The set of such parameters may depend on $S$.
To bound the size of the intersection from below, we construct a
polynomial minorant for $\ind_{\calG}$.

Since $C_{\{i\}}(u)=\alpha$ for every $i$, we have
\[
 \calG=\{u\in\F_p^K:C_S(u)\ge a_S-\eps\text{ for every }S\in\calS\}.
\]
 \par\medskip
\noindent\textbf{Case 1 ($\alpha=1$).} Then $f=1$ everywhere and $\calG=\F_p^K$.
 \par\medskip
\noindent\textbf{Case 2 ($\alpha<1$ and $\alpha^2\le\eps$).} Then $\calG=\F_p^K$. Indeed, for
$S\in\calS$ we have $|S|\ge2$ and hence $a_S=\alpha^{|S|}\le\alpha^2$.
Thus, for every $u\in\F_p^K$,
\[
 C_S(u)\ge0\ge\alpha^2-\eps\ge a_S-\eps.
\]
In either case, the choice in~\eqref{eq:Dk} satisfies $D_k\ge\log 8$, so
\[
 \nu(\calG)=1\ge 2e^{-D_k/\eps}.
\]

 \par\medskip
\noindent\textbf{Case 3.} Suppose $\sqrt{\eps}<\alpha<1$. In this range
$\alpha>0$, so Lemma~\ref{lem:common-weight} applies. For
$2\le s\le K$, write
\[
 \calS_s\coloneqq\{S\in\calS:|S|=s\},\qquad
 |\calS_s|=\binom Ks.
\]
For $S\in\calS$, we majorize $\ind_{\{C_S<a_S-\eps\}}$ by a
polynomial in $C_S$ on the interval $[0,1]$. Set
\begin{equation}\label{eq:phi}
 \begin{aligned}
 b&\coloneqq\left\lceil\frac{\log(8K)}{\log(1+\eps)}\right\rceil,
 \qquad m_s\coloneqq sb,\\
 \Phi_S(t)&\coloneqq (1+a_S-t)^{m_{|S|}} &&(0\le t\le1),\\
 \Psi(u)&\coloneqq 1-\sum_{S\in\calS}
       \frac{\Phi_S(C_S(u))}{(1+\eps)^{m_{|S|}}}.
 \end{aligned}
\end{equation}
For each $S\in\calS$ we have
\[
 \begin{aligned}
  0\le t<a_S-\eps &\quad\Longrightarrow\quad \Phi_S(t)>(1+\eps)^{m_{|S|}},\\
  a_S\le t\le1 &\quad\Longrightarrow\quad \Phi_S(t)\le1.
 \end{aligned}
\]
Each term subtracted in~\eqref{eq:phi} is nonnegative because
$0\le C_S(u)\le1$. Hence $\Psi(u)\le1$. If $u\notin\calG$, then
$C_S(u)<a_S-\eps$ for some $S\in\calS$, so
\[
 \frac{\Phi_S(C_S(u))}{(1+\eps)^{m_{|S|}}}
 =\left(\frac{1+a_S-C_S(u)}{1+\eps}\right)^{m_{|S|}}>1.
\]
Thus $\Psi$ is negative on $\calG^c$ and at most $1$ on $\calG$.
This proves the pointwise inequality
\begin{equation}\label{eq:minorant}
 \Psi\le\ind_{\calG},
\end{equation}
which gives a lower bound for the number of parameters in
$\mathcal D_0$ in terms of a weighted average. At $C_S(u)=0$ the
contribution of $S$ to $1-\Psi(u)$ is
\[
 \frac{\Phi_S(0)}{(1+\eps)^{m_{|S|}}}
 =\left(\frac{1+a_S}{1+\eps}\right)^{m_{|S|}}.
\]
When $a_S>\eps$, this quantity grows exponentially with $m_{|S|}$.
Lemma~\ref{lem:common-weight} allows us to bound these contributions
using the marginals of $W$ under $\mu$. To see how the weighted
average under $\nu$ gives a lower bound for $\nu(\calG)$, let $M>0$
and $0\le W\le M$. Although $\Psi$ may be negative on $\calG^c$,
$\Psi\le\ind_{\calG}$ holds pointwise and $W\ge0$, so multiplying this
inequality by $W$ gives
\[
 W\Psi\le W\ind_{\calG}\le M\ind_{\calG},
 \qquad
 \E_\nu[W\Psi]\le M\nu(\calG).
\]
Hence
\[
 \nu(\calG)\ge \frac{1}{M}\E_\nu[W\Psi].
\]
We choose a single sample size $r$ for the common weight. For
$S\in\calS$, put $s=|S|$ and $a_S=\alpha^s$. The factor $C_S^r$ in
the marginal bound requires $t^r\Phi_S(t)$ to be nondecreasing on
$[0,a_S]$. For $0<t\le a_S$,
\[
 \frac{d}{dt}\log\bigl(t^r(1+a_S-t)^{m_s}\bigr)
 =\frac rt-\frac{m_s}{1+a_S-t}
 \ge\frac r{a_S}-m_s,
\]
since $t\le a_S$ and $1+a_S-t\ge1$. Thus it suffices to have
$r\ge m_sa_S=bs\alpha^s$ for every $2\le s\le K$. We choose
\begin{equation}\label{eq:parameters}
 r\coloneqq\left\lceil b\max_{2\le s\le K}s\alpha^s\right\rceil.
\end{equation}
In particular, $r\ge1$ and $r\ge m_sa_S$ for every $S\in\calS$.
Since $\Phi_S(a_S)=1$, integration from $t$ to $a_S$ for
$0<t\le a_S$ gives
\[
 \log\frac{a_S^r}{t^r\Phi_S(t)}
 =\int_t^{a_S}\left(\frac rv-\frac{m_s}{1+a_S-v}\right)\,dv
 \ge (r/a_S-m_s)(a_S-t)\ge0.
\]
Exponentiating gives $t^r\Phi_S(t)\le a_S^r$. At $t=0$ the
left-hand side vanishes because $r\ge1$. For $a_S\le t\le1$, we
have $0\le1+a_S-t\le1$, so $(1+a_S-t)^{m_s}\le1$. We have proved
that for every $S\in\calS$,
\begin{equation}\label{eq:key}
 \begin{aligned}
 0\le t\le a_S&\quad\Longrightarrow\quad
       t^r(1+a_S-t)^{m_s}\le a_S^r,\\
 a_S\le t\le1&\quad\Longrightarrow\quad
       (1+a_S-t)^{m_s}\le1.
 \end{aligned}
\end{equation}
For a fixed $S\in\calS$, the first inequality in~\eqref{eq:key}
controls $(C_S/a_S)^r\Phi_S(C_S)$ when $C_S<a_S$. Since
$\Phi_S(C_S)$ depends only on $u_S$, it suffices to bound the
marginal $W_S$ by a multiple of $(C_S/a_S)^r$.

Apply Lemma~\ref{lem:common-weight} with $r$ as in~\eqref{eq:parameters}.
It gives a single weight $W$ of the form~\eqref{eq:weight-form} with
\[
 \tfrac12\le\E_\mu W\le1,\qquad 0\le W\le M,\qquad
 M=\left(\frac{2}{\alpha^r}\right)^K.
\]
For a fixed $S\in\calS$, put $s=|S|$ and $a=a_S=\alpha^s$.
For any real-valued function $F$ of $u_S$, averaging first
over $u_{S^c}$ gives
\begin{equation}\label{eq:marginal-identity}
 \begin{aligned}
 \E_\mu[W(u)F(u_S)]
 &=\E_{u_S}\bigl[F(u_S)\E_{u_{S^c}}W(u)\bigr]\\
 &=\E_{u_S}[W_S(u_S)F(u_S)].
 \end{aligned}
\end{equation}
By~\eqref{eq:marginal-bound},
\[
 W_S(u_S)\le2^{s-1}\left(\frac{C_S(u_S)}{a}\right)^r.
\]
We split the average of $W\Phi_S(C_S)$ into two cases.
 \par\medskip
\noindent\textbf{Case 3.1.} Suppose $C_S\ge a$. The second inequality in~\eqref{eq:key} gives
\[
 \E_\mu[W\ind_{\{C_S\ge a\}}\Phi_S(C_S)]\le\E_\mu W\le1.
\]
 \par\medskip
\noindent\textbf{Case 3.2.} Suppose $C_S<a$. For this case, define
\[
 F_S(u_S)\coloneqq \ind_{\{C_S(u_S)<a\}}\Phi_S(C_S(u_S)).
\]
We apply~\eqref{eq:marginal-identity} with $F=F_S$ and use
the first inequality in~\eqref{eq:key} to obtain
\[
 \begin{aligned}
 \E_\mu[W(u)F_S(u_S)]
 &=\E_{u_S}[W_S(u_S)F_S(u_S)]\\
 &\le 2^{s-1}a^{-r}\E_{u_S}
      [\ind_{\{C_S<a\}}\,C_S^r\Phi_S(C_S)]\\
 &\le 2^{s-1}a^{-r}a^r=2^{s-1}.
 \end{aligned}
\]
Adding the two contributions gives
\begin{equation}\label{eq:common-weight-free}
 \E_\mu[W\Phi_S(C_S)]\le1+2^{s-1}\le2^s.
\end{equation}
This estimate holds uniformly for every $S\in\calS$ with $|S|=s$,
while $W$ is the same weight for all $S$. By~\eqref{eq:weight-bounds},
$\E_\mu W\ge1/2$. The choice of $b$ in~\eqref{eq:phi} gives
$(1+\eps)^b\ge8K$. Since $\binom Ks\le K^s$ for $2\le s\le K$,
we obtain
\begin{equation}\label{eq:free}
 \begin{aligned}
 \E_\mu[W(1-\Psi)]
 &=\sum_{s=2}^K\frac{1}{(1+\eps)^{sb}}
      \sum_{S\in\calS_s}\E_\mu[W\Phi_S(C_S)]\\
 &\le\sum_{s=2}^K\binom Ks\frac{2^s}{(1+\eps)^{sb}}
 \le\sum_{s=2}^K4^{-s}\le\frac1{12}.
 \end{aligned}
\end{equation}
Consequently,
\begin{equation}\label{eq:weightedmean}
 \E_\mu[W\Psi]=\E_\mu W-\E_\mu[W(1-\Psi)]
 \ge\frac12-\frac1{12}=\frac5{12}.
\end{equation}
We then take $p$ sufficiently large that $\E_\nu[W\Psi]$ and
$\E_\mu[W\Psi]$ differ by at most $1/8$. It follows that
$\E_\nu[W\Psi]\ge5/12-1/8=7/24\ge1/4$.

We now compare the two weighted averages. For $F\colon\F_p^K\to\R$,
set
\[
 \operatorname{Err}(F)\coloneqq\E_\nu F-\E_\mu F.
\]
Lemma~\ref{lem:mixed-moments} gives, uniformly for $S\in\calS$ and
$j\ge0$,
\[
 |\operatorname{Err}(W)|\le MC_0p^{-\eta},\qquad
 |\operatorname{Err}(W C_S^j)|\le MC_0p^{-\eta}.
\]
By~\eqref{eq:phi},
\begin{equation}\label{eq:error-split}
 \operatorname{Err}(W\Psi)
 =\operatorname{Err}(W)-\sum_{S\in\calS}
   \frac{\operatorname{Err}(W\Phi_S(C_S))}{(1+\eps)^{m_{|S|}}}.
\end{equation}
For a fixed $S\in\calS$, put $s=|S|$. Expanding by the binomial theorem,
\[
 \Phi_S(t)=\sum_{j=0}^{sb}b_{S,j}t^j,\qquad
 b_{S,j}\coloneqq(-1)^j\binom{sb}{j}(1+a_S)^{sb-j}.
\]
The sum of the absolute values of these coefficients satisfies
\[
 \sum_{j=0}^{sb}|b_{S,j}|=(2+a_S)^{sb}\le3^{sb},
\]
since $a_S\le1$. Applying the mixed-moment estimate term by term,
including the constant term, gives
\begin{equation}\label{eq:phi-error}
 \begin{aligned}
 |\operatorname{Err}(W\Phi_S(C_S))|
 &\le MC_0p^{-\eta}\sum_{j=0}^{sb}|b_{S,j}|\\
 &\le 3^{sb}MC_0p^{-\eta}.
 \end{aligned}
\end{equation}
Substituting~\eqref{eq:phi-error} into~\eqref{eq:error-split}, we obtain
\begin{equation}\label{eq:error}
 \begin{aligned}
 |\operatorname{Err}(W\Psi)|
 &\le MC_0p^{-\eta}\left(1+\sum_{s=2}^K\binom Ks
       \frac{3^{sb}}{(1+\eps)^{sb}}\right)\\
 &\le MC_0p^{-\eta}(1+3^b)^K.
 \end{aligned}
\end{equation}
It remains to bound $M$ uniformly in $\alpha$. Since
$M=(2/\alpha^r)^K$, we have
\[
 \log M=K\log2+Kr\log(1/\alpha).
\]
For every integer $s\ge2$ and $0<x\le1$, set
$y=s\log(1/x)\ge0$. Then
\[
 sx^s\log(1/x)=ye^{-y},\qquad
 \frac{d}{dy}(ye^{-y})=e^{-y}(1-y).
\]
The derivative is nonnegative for $0\le y\le1$ and nonpositive for
$y\ge1$. Hence the maximum is $1/e$, attained at $y=1$, or
$x=e^{-1/s}$. By~\eqref{eq:parameters},
$r\le b\max_{2\le s\le K}s\alpha^s+1$. Multiplying by
$\log(1/\alpha)$ and applying the preceding maximum gives
\[
 \begin{aligned}
 r\log(1/\alpha)
 &\le b\max_{2\le s\le K}s\alpha^s\log(1/\alpha)
       +\log(1/\alpha)\\
 &\le\frac be+\log(1/\alpha)
 \le\frac be+\frac12\log(1/\eps).
 \end{aligned}
\]
The last inequality uses $\alpha>\sqrt{\eps}$. This cutoff controls
the contribution of the ceiling in the definition of $r$; the
complementary range $\alpha^2\le\eps$ was already settled in Case 2.
Also, since $1+3^b\le2\cdot3^b$, we have
$\log(1+3^b)\le\log2+b\log3$. Consequently,
\[
 \log\bigl(8M(1+3^b)^K\bigr)
 \le\log8+2K\log2+Kb\left(\log3+\frac1e\right)
       +\frac K2\log(1/\eps).
\]
For $0<\eps\le1/2$, define
$g(x)=\log(1+x)-2x/(2+x)$ for $0\le x\le1/2$. Then $g(0)=0$ and
\[
 g'(x)=\frac{x^2}{(1+x)(2+x)^2}\ge0.
\]
It follows that
\[
 \log(1+\eps)\ge\frac{2\eps}{2+\eps}\ge\frac{4\eps}{5}.
\]
Using the definition of $b$ and the ceiling bound $\lceil t\rceil\le t+1$,
we obtain
\[
 \eps b\le\frac{\eps}{\log(1+\eps)}\log(8K)+\eps
 \le\frac54\log(8K)+\frac12.
\]
Finally, with $z=\log(1/\eps)\ge0$, the same maximum calculation gives
$\eps\log(1/\eps)=ze^{-z}\le1/e$. Substituting these estimates gives
\[
 \eps\log\bigl(8M(1+3^b)^K\bigr)
 \le\frac12\log8+K\log2
   +K\left(\frac54\log(8K)+\frac12\right)
      \left(\log3+\frac1e\right)+\frac K{2e}.
\]
Using $\frac12\log8<1.05$, $\log2<0.7$,
$\log3+1/e<1.5$ and $1/(2e)<0.2$, the right-hand side is at most
$1.05+1.65K+1.875K\log(8K)$. Since $K\ge2$,
\[
 1.05+1.65K+1.875K\log(8K)
 \le2.175K+1.875K\log(8K)
 \le3K\log(8K),
\]
where the last inequality follows from $\log(8K)>2.7$. Thus
\begin{equation}\label{eq:Dk}
 \eps\log\bigl(8M(1+3^b)^K\bigr)\le D_k,
 \qquad D_k\coloneqq3K\log(8K).
\end{equation}
In particular, $D_k\ge\log8$. Exponentiating~\eqref{eq:Dk} gives
\begin{equation}\label{eq:budget}
 8M(1+3^b)^K\le e^{D_k/\eps}.
\end{equation}

It now suffices to have $C_0p^{-\eta}\le e^{-D_k/\eps}$ in the mixing
estimate. Indeed, under this assumption,~\eqref{eq:error}
and~\eqref{eq:budget} give
\[
 \begin{aligned}
 \big|\E_\nu[W\Psi]-\E_\mu[W\Psi]\big|
  &\le MC_0p^{-\eta}(1+3^b)^K\\
 &\le \tfrac18 e^{D_k/\eps}e^{-D_k/\eps}=\tfrac18.
 \end{aligned}
\]
Thus $\E_\nu[W\Psi]\ge1/4$ by~\eqref{eq:weightedmean}. To bound
$\nu(\calG)$, recall that $0\le W\le M$. By~\eqref{eq:minorant},
\[
 W\Psi\le W\ind_{\calG}\le M\ind_{\calG}.
\]
Taking expectations under $\nu$ gives
\begin{equation}\label{eq:conversion}
 \begin{aligned}
 M\nu(\calG)&\ge\E_\nu[W\Psi]\\
             &\ge\E_\mu[W\Psi]-\tfrac18
              \ge\tfrac5{12}-\tfrac18=\tfrac7{24}\ge\tfrac14.
 \end{aligned}
\end{equation}
Dividing~\eqref{eq:conversion} by $M$ and using
$8M(1+3^b)^K\le e^{D_k/\eps}$
from~\eqref{eq:budget}, we obtain
\[
 \nu(\calG)\ge\frac{1}{4M}=\frac{2}{8M}\ge 2e^{-D_k/\eps}.
\]
Since $D_k\ge\log 8$, the same bound holds when $\alpha=1$ or
$\alpha^2\le\eps$. Recalling~\eqref{eq:counting}, we have proved
that for every $f\colon\F_p\to[0,1]$,
\begin{equation}\label{eq:transfer}
 p\ge\kappa_{\mathrm{mix}},\qquad
 C_0p^{-\eta}\le e^{-D_k/\eps}
 \quad\Longrightarrow\quad
 \frac{|\mathcal D_0|}{p}=\nu(\calG)\ge 2e^{-D_k/\eps}.
\end{equation}
It remains to specify how large $p$ must be. The lower bound for
$|\mathcal D_0|/p$ in~\eqref{eq:transfer} depends only on $k$ and
$\eps$, whereas the lower bound on $p$ also depends on the constants
in the mixing estimate of Lemma~\ref{lem:poly-mix}.
With $D_k$ as in~\eqref{eq:Dk}, set
\begin{equation}\label{eq:CP-choice}
 \CP\coloneqq \max\left\{D_k+2,\,
 \frac{D_k+\log C_0}{\eta},\,
 \frac12\log\kappa_{\mathrm{mix}}\right\}.
\end{equation}
Suppose that $p\ge e^{\CP/\eps}$. Since $\eps\le1/2$, the last
term in~\eqref{eq:CP-choice} ensures that
\[
 p\ge e^{\CP/\eps}\ge e^{2\CP}\ge\kappa_{\mathrm{mix}}.
\]
The second term gives $\eta\CP\ge D_k+\log C_0$. Since $C_0\ge1$
and $\eps\le1/2$, we obtain
\[
 \begin{aligned}
 \log\bigl(C_0p^{-\eta}\bigr)
 &=\log C_0-\eta\log p\\
 &\le\log C_0-\frac{\eta\CP}{\eps}
 \le\log C_0-\frac{D_k+\log C_0}{\eps}\\
 &=-\frac{D_k+(1-\eps)\log C_0}{\eps}
  \le-\frac{D_k}{\eps}.
 \end{aligned}
\]
Set $X\coloneqq p\,e^{-D_k/\eps}$. We have verified both hypotheses
of~\eqref{eq:transfer}, so
\[
 |\mathcal D_0|\ge 2X.
\]
Since the polynomials have zero constant terms, all the shifts vanish
at $d=0$. For each nonempty $S\subseteq[k]_0$, put $s=|S|$.
By Jensen's inequality,
\[
 \E_{w\in\F_p}\prod_{i\in S}f(w+P_i(0))
 =\E_{w\in\F_p}f(w)^s\ge\alpha^s.
\]
Thus $0\in\mathcal D_0$. The first term in~\eqref{eq:CP-choice}
gives $\CP\ge D_k+2$, so
\[
 X=p\,e^{-D_k/\eps}\ge e^{(\CP-D_k)/\eps}\ge e^4>1.
\]
Put $\mathcal D\coloneqq \mathcal D_0\setminus\{0\}$. Then
\[
 |\mathcal D|=|\mathcal D_0|-1\ge2X-1\ge X.
\]
Since $|\mathcal D|$ is an integer, we have proved
\begin{equation}\label{eq:weighted-result}
 \begin{gathered}
 |\mathcal D|\ge\left\lceil p\,e^{-D_k/\eps}\right\rceil,\\
 \E_{w\in\F_p}\prod_{i\in S} f(w+P_i(d))\ge\alpha^{|S|}-\eps
 \qquad(d\in\mathcal D,\ \varnothing\ne S\subseteq[k]_0).
 \end{gathered}
\end{equation}
For $f=\ind_A$ the average is $N_S(d)/p$. Multiplying by $p$
gives~\eqref{eq:popular}.
\end{proof}
\begin{proof}[\normalfont\bfseries Proof of Corollary~\ref{cor:weighted}]
The first assertion follows from~\eqref{eq:weighted-result}. For the
second, fix $d\in\mathcal D$ and take a weighted average over the
subconfigurations containing the initial term $x$.

Let $\theta=(\theta_1,\ldots,\theta_k)\in[0,1]^k$. Choose each
$i\in[k]$ independently with probability $\theta_i$.
For $T\subseteq[k]$, let $w_T$ be the probability of selecting
precisely the indices in $T$, and let $H_T(d)$ be the polynomial
average corresponding to $S=\{0\}\cup T$. Thus
\[
 \begin{aligned}
 w_T&\coloneqq \prod_{i\in T}\theta_i
          \prod_{i\in[k]\setminus T}(1-\theta_i),\\
 H_T(d)&\coloneqq \E_{x\in\F_p}\left[f(x)\prod_{i\in T}f(x+P_i(d))\right].
 \end{aligned}
\]
The weights satisfy
\[
 w_T\ge0,\qquad
 \sum_{T\subseteq[k]}w_T
 =\prod_{i=1}^k\bigl(\theta_i+(1-\theta_i)\bigr)=1.
\]
For $T=\varnothing$, only the factor $f(x)$ remains in the average
$H_T(d)$. For $T\ne\varnothing$ we apply~\eqref{eq:weighted-result}
with $S=\{0\}\cup T$. Thus
\[
 H_\varnothing(d)=\alpha,\qquad
 H_T(d)\ge\alpha^{|T|+1}-\eps
       \quad(\varnothing\ne T\subseteq[k]).
\]
The term with $T=\varnothing$ contributes exactly $w_\varnothing\alpha$.
For $T\ne\varnothing$, the contribution to the error in the lower bound
is at most $w_T\eps$. Expanding the product, we obtain
\[
 \begin{aligned}
 &\E_{x\in\F_p}\left[f(x)\prod_{i=1}^k
   \bigl(1-\theta_i+\theta_i f(x+P_i(d))\bigr)\right]\\
 &\qquad=\sum_{T\subseteq[k]}w_T H_T(d)\\
 &\qquad\ge\sum_{T\subseteq[k]}w_T\alpha^{|T|+1}
             -\eps\sum_{\varnothing\ne T\subseteq[k]}w_T.
 \end{aligned}
\]
Using the formula for $w_T$, we factor the main term as
\[
 \begin{aligned}
 \sum_{T\subseteq[k]}w_T\alpha^{|T|+1}
 &=\alpha\sum_{T\subseteq[k]}\prod_{i\in T}(\theta_i\alpha)
                  \prod_{i\in[k]\setminus T}(1-\theta_i)\\
 &=\alpha\prod_{i=1}^k(1-\theta_i+\theta_i\alpha),
 \end{aligned}
\]
and the total error in the lower bound is at most
\[
 \eps\sum_{\varnothing\ne T\subseteq[k]}w_T
 =\eps(1-w_\varnothing)
 =\eps\left(1-\prod_{i=1}^k(1-\theta_i)\right)
 \le\eps.
\]
Since $d$ was fixed independently of $\theta$, the inequality holds
simultaneously for all $\theta\in[0,1]^k$.
\end{proof}

\noindent\textbf{Remark on the constants.}
The improved dependence on $k$ comes from assigning degree
$m_s=sb$ to the polynomial associated with each subconfiguration of
size $s$. Since there are $\binom Ks$ such subconfigurations and the
common-weight estimate contributes at most $2^s$ to each one, the total
weighted contribution is bounded by $\sum_{s=2}^K4^{-s}\le1/12$.
For the transfer from $\mu$ to $\nu$, the coefficient sum for a
polynomial of degree $sb$ is at most $3^{sb}$. Together with the choice
of $r$ in~\eqref{eq:parameters}, this yields the convenient bound
$D_k=3K\log(8K)$, where $K=k+1$. The numerical factor $3$ is not
optimized.

The threshold constant $\CP$ is given in~\eqref{eq:CP-choice}
in terms of $C_0$, $\eta$ and $\kappa_{\mathrm{mix}}$ from
Lemma~\ref{lem:poly-mix}. These are the $\mathcal P$-dependent
constants supplied by Peluse's mixing estimate; the threshold in its
specialization also excludes prime divisors of a fixed nonzero minor of
the coefficient matrix and of the leading coefficients. Thus $D_k$ is
explicit in $k$, whereas the dependence of $\CP$ on the degrees and
coefficients of $\mathcal P$ is not quantitatively tracked. The bound
is single-exponential in $1/\eps$, but we do not evaluate $\CP$
numerically in terms of those polynomial data.

\noindent\textbf{AI use.} ChatGPT and Codex (OpenAI) assisted with
reference searches, comparisons with earlier results, drafting
explanatory passages, language editing, and typesetting. The authors are
responsible for the
mathematical arguments and the final text.

\end{document}